\documentclass[11pt,reqno]{amsart}
\usepackage[T1]{fontenc}
\usepackage{lmodern}
\usepackage{amsmath,amssymb}
\usepackage[margin=1.1in]{geometry}
\usepackage{microtype}
\usepackage{xcolor}
\usepackage{tikz}
\usepackage[colorlinks=true,linkcolor=blue,citecolor=magenta,urlcolor=blue]{hyperref}
\hypersetup{pdftitle={Mean width and the Minkowski inequality for closed embedded surfaces},pdfauthor={Tianci Luo and Yong Wei}}

\newtheorem{theorem}{Theorem}[section]
\newtheorem{corollary}[theorem]{Corollary}
\newtheorem{proposition}[theorem]{Proposition}
\theoremstyle{remark}

\numberwithin{equation}{section}

\newcommand{\R}{\mathbb R}
\newcommand{\Sph}{\mathbb S}
\newcommand{\W}{\mathcal W}
\DeclareMathOperator{\conv}{conv}

\title[Mean width and the Minkowski inequality]{Mean width and the Minkowski inequality\\ for closed embedded surfaces}
\author{Tianci Luo}
\author{Yong Wei}
\address{School of Mathematical Sciences, University of Science and Technology of China, Hefei, Anhui 230026, China}
\email{Luo\_tianci@mail.ustc.edu.cn}
\email{yongwei@ustc.edu.cn}

\subjclass[2020]{53A05, 52A40}
\keywords{Minkowski inequality, total mean curvature, mean width, outward-minimizing hull}
\thanks{This work was supported by the National Key Research and Development Program of China (2021YFA1001800), National Natural Science Foundation of China (No.~12531002) and the Fundamental Research Funds for the Central Universities.}

\begin{document}

\begin{abstract}
We give a short proof that the round sphere uniquely minimizes total absolute mean curvature among closed connected embedded $C^{1,1}$ surfaces of prescribed area in $\R^3$. This answers a question of Dalphin, Henrot, Masnou and Takahashi. As a consequence, we obtain the sharp Minkowski inequality for closed mean-convex surfaces. The first variation of area under dilations gives an estimate for the area lost in passing to the strictly outward-minimizing hull. Applying Topping's mean-width estimate to the boundary of this hull, we bound the Minkowski deficit of the convex hull by that of the original surface.
\end{abstract}

\maketitle

\section{Introduction}

The classical Minkowski inequality \cite[\S 7]{Minkowski} is a special case of the Alexandrov-Fenchel inequalities for convex bodies. It states that the round sphere minimizes the total mean curvature among closed convex surfaces in $\R^3$ of the same area. Precisely, for a convex surface $\Sigma\subset \R^3$, there holds 
\begin{equation}\label{eq:mink}
  \int_\Sigma H\,d\mu \geq \sqrt{4\pi|\Sigma|}~,
\end{equation}
where we denote $H=(\kappa_1+\kappa_2)/2$ for the mean curvature with respect to the outward unit normal, $|\Sigma|$ for the area of $\Sigma$ and $d\mu$ for its area element.  

It's an open question whether \eqref{eq:mink} holds for closed mean-convex surfaces in $\R^3$.  Gibbons~\cite{Gibbons} recalled that the same question had arisen in his early work on collapsing null shells. Guan and Li~\cite{GL} proved the inequality \eqref{eq:mink} for star-shaped and mean-convex domains by using the smooth inverse mean curvature flow. For outward-minimizing boundaries, Huisken~\cite{Huisken} (see the statement in \cite[Theorem~6]{GL})  also proved \eqref{eq:mink} using the weak inverse mean curvature flow developed with Ilmanen~\cite{HI}. 
Recently, Agostiniani, Fogagnolo and Mazzieri~\cite{AFM} proved \eqref{eq:mink} for smooth outward-minimizing boundaries by using nonlinear potential theory.

In general, for surfaces whose mean curvature changes sign, the inequality \eqref{eq:mink} may not be true as exhibited in a recent work by  Chodosh, Eichmair and Koerber~\cite[Theorem~3]{CEK}. On the other hand, Dalphin, Henrot, Masnou and Takahashi~\cite[Theorem~1.3 and Table~1]{DHMT} proved the sharp inequality for total absolute mean curvature on axially symmetric embedded $C^{1,1}$ two-spheres and characterized equality. They asked whether the conclusion holds without axial symmetry. 

The first result of this paper answers the question of Dalphin, Henrot, Masnou and Takahashi \cite{DHMT}.

\begin{theorem}\label{thm:main}
Let $\Sigma\subset\R^3$ be a closed connected embedded surface of class $C^{1,1}$. Then
\begin{equation}\label{eq:main}
  \int_\Sigma |H|\,d\mu \geq \sqrt{4\pi|\Sigma|}\,.
\end{equation}
Equality holds if and only if $\Sigma$ is a round sphere.
\end{theorem}

As an application, we confirm the Minkowski inequality conjecture as formulated in Chodosh, Eichmair and Koerber~\cite[Conjecture~9]{CEK}. 

\begin{corollary}\label{cor:meanconvex}
Let $\Sigma\subset\R^3$ be a closed embedded surface of class
$C^{1,1}$. If $H\geq0$ almost everywhere on $\Sigma$, then the Minkowski inequality \eqref{eq:mink} holds.  
Equality holds if and only if $\Sigma$ is a round sphere.
\end{corollary}

Indeed, Theorem~\ref{thm:main} applies to each connected component $\Sigma_i$ of $\Sigma$, since $|H|=H\geq 0$ a.e. on $\Sigma$. Summing and using $\sum_i\sqrt{|\Sigma_i|}\geq\sqrt{\sum_i|\Sigma_i|}$ gives the result. The latter inequality is strict when there is more than one component. 

To prove Theorem~\ref{thm:main}, the main step is to estimate
the loss of boundary area when a domain is replaced by its
outward-minimizing hull. For a smooth bounded domain $\Omega$ with connected boundary $\Sigma$,
we apply the estimate in \cite[Theorem~1.1]{AFM} to get a lower bound $\int_\Sigma |H|\,d\mu\geq\sqrt{4\pi|S|}$, where $S$ is the boundary
of the strictly outward-minimizing hull of $\Omega$. The area $|S|$ can be
strictly smaller than $|\Sigma|$. Set $I_*=\int_S H_S\,d\mu$ and $d=\int_{\Sigma\setminus S}|H|\,d\mu$.
Then $\int_\Sigma |H|\,d\mu=I_*+d$.
Let $R$ be the radius of a smallest ball containing $\Sigma$. The first
variation of area under dilations about its center gives
$|\Sigma|-|S|\leq Rd$. Applying Topping's mean width estimate~\cite[Theorem~1.4]{Topping}
to $S$ and then using Linhart's inequality~\cite{Linhart}, we obtain
$I_*\geq 2\pi R$. Thus the cross term in $(I_*+d)^2$ satisfies
\begin{equation*}
  2I_*d \geq 4\pi R d \geq 4\pi\bigl(|\Sigma|-|S|\bigr).
\end{equation*}
Then using $|S|\leq|\partial(\conv\Sigma)|$, we obtain the deficit
comparison in Proposition~\ref{prop:comparison}. This proves \eqref{eq:main} for smooth case. The $C^{1,1}$ case follows from the approximation. For the rigidity, we note that the equality in~\eqref{eq:comparison} implies that the convex hull is a ball. Its supporting
planes show that its boundary lies in $\Sigma$, and connectedness then gives $\Sigma=\partial(\conv\Sigma)$ is a round sphere.

\medskip
\noindent\textbf{Note added.}
We completed this paper on November 29, 2026. During our final checks we learned of independent proofs by Li and Li and by Fogagnolo and Mazzieri. Li and Li treat strictly mean-convex
embedded two-spheres \cite{LLspheres} and total absolute mean curvature
on closed embedded surfaces of arbitrary genus \cite{LLsurfaces} by
analysis on the sphere of normal directions. Fogagnolo and
Mazzieri \cite{FM} compare the deficits of a smooth domain, its
mean convex hull and its convex hull. Their proof and ours use Topping's
work and the first variation under dilations. We apply Topping's
mean-width estimate directly to the boundary of the strictly
outward-minimizing hull.

\medskip
\noindent\textbf{Acknowledgements.}
We would like to thank Prof. Peter Topping for his interest in this work and for his helpful
suggestions.

\section{Mean width and the outward-minimizing hull}

We first recall the definition of mean width of a compact set. Let $X\subset\R^3$ be a compact nonempty set. For each direction $e\in\Sph^2$, let 
\begin{equation*}
  w_X(e)=\max_{x\in X}\langle x,e\rangle-\min_{x\in X}\langle x,e\rangle\,,
  \qquad
  \W(X)=\frac12\int_{\Sph^2}w_X(e)\,d\sigma(e)\,,
\end{equation*}
where $d\sigma$ is the area element of the unit sphere $\mathbb{S}^2$. Then $\W(X)$ is $2\pi$ times the mean width of $X$, and the convex hull $\conv X$ has the same mean width as $X$. For a closed connected embedded $C^{1,1}$ surface $S$, Topping \cite[Theorem~1.4 and Remark~1.5]{Topping} recently proved the following mean width estimate
\begin{equation}\label{eq:topping}
  \int_S (H_S)_+\,d\mu \geq \W(S)\,,
  \qquad (H_S)_+=\max\{H_S,0\}\,.
\end{equation}
For closed connected immersed surfaces, the corresponding estimate in terms of total absolute mean curvature was obtained in Miura \cite[Theorem~1.1]{Miura}.

For a convex body $K\subset\R^3$ with nonempty interior, write $P(K)=|\partial K|$. We have the following Steiner formula
\begin{equation}\label{s2.steiner}
  |K+tB|=|K|+P(K)t+\W(K)t^2+\frac{4\pi}{3}t^3\,,\qquad t\geq 0\,,
\end{equation}
where $B$ is the closed unit ball and $|\cdot|$ denotes the volume. The classical Minkowski inequality for convex bodies (see Schneider~\cite[(7.66) and \S~7.6]{Schneider}) gives 
\begin{equation}\label{eq:convex}
  \W(K)^2\geq 4\pi P(K)\,,
\end{equation}
with equality exactly when $K$ is a ball. Let $R$ denote the circumradius of $K$. In $\R^3$ the first intrinsic
volume satisfies $\W(K)=\pi V_1(K)$. By Linhart's \cite{Linhart} inequality
$V_1(K)\geq 2R$ (see also B\"or\"oczky and Hug~\cite[Theorem~1.4(i)]{BH}), we have
\begin{equation}\label{eq:radius}
  \W(K)\geq 2\pi R\,.
\end{equation}

\begin{proposition}\label{prop:comparison}
Let $\Sigma=\partial\Omega$ be a smooth closed connected embedded surface in $\R^3$, with $\Omega$ be the bounded domain enclosed by $\Sigma$. Let $K=\conv\Sigma$ be the convex hull of $\Sigma$ and $S$ be the boundary of the strictly outward-minimizing hull of $\Omega$. Then
\begin{equation}\label{eq:comparison}
  \left(\int_\Sigma |H|\,d\mu\right)^2-4\pi|\Sigma|
  \geq \left(\int_{\Sigma\setminus S}|H|\,d\mu\right)^2+\W(K)^2-4\pi P(K)\,.
\end{equation}
\end{proposition}

\begin{proof}
Among the bounded sets of finite perimeter that contain $\Omega$ and have least perimeter, the strictly outward-minimizing hull $E=\Omega^*$ is the maximal-volume solution~\cite[Definition~5.2 and (5.2)]{AFM}. We take its open representative. The regularity theorem for the obstacle problem \cite[Theorem~5.3]{AFM} implies that $E$ has a $C^{1,1}$  boundary $S=\partial E$. Since $\Omega$ lies in one component and deleting any other component would decrease perimeter, the set $E$ is connected. The exterior of $E$ is also connected, because filling a bounded component of $\R^3\setminus\overline E$ would also decrease perimeter. To see that $S$ is connected, let $\Gamma$ be one of its components. By the Jordan-Brouwer separation theorem, $E$ and its exterior occupy opposite sides of $\Gamma$ near $\Gamma$. The connectedness implies that they stay on those sides, so their common boundary is contained in $\Gamma$ and then $S$ is connected.

Denote $C=\Sigma\cap S$ the contact set and write $H_*$ for the mean curvature of $S$ with its outward unit normal. The contact formula of Huisken and Ilmanen~\cite[(1.15)]{HI} gives
\begin{equation*}
  H_*=0\quad\text{on }S\setminus C,\qquad
  H_*=H\geq 0\quad\text{a.e. on }C\,.
\end{equation*}
The outward unit normals agree on $C$, by tangency and the inclusion $\Omega\subset E$. Set
\begin{equation*}
  I=\int_\Sigma |H|\,d\mu,\qquad I_*=\int_S H_*\,d\mu,\qquad
  d=I-I_*=\int_{\Sigma\setminus C}|H|\,d\mu\,.
\end{equation*}
In particular, $d\geq 0$. Figure~\ref{fig:hull-contact} illustrates
the portion of $\Sigma$ that contributes to $d$.

\begin{figure}[htbp]
\centering
\begin{tikzpicture}[x=1cm,y=1cm,font=\small,
                    line cap=round,line join=round]
  \coordinate (L) at (-1.20,0.98);
  \coordinate (R) at ( 1.87,1.32);

  \def\commonarc{%
    .. controls (-1.70,1.14) and (-2.53,1.46) .. (-2.93,1.12)
    .. controls (-3.33,0.78) and (-3.62,0.03) .. (-3.25,-0.63)
    .. controls (-2.88,-1.29) and (-2.12,-1.51) .. (-1.37,-1.45)
    .. controls (-0.62,-1.39) and (0.10,-1.93) .. (0.91,-1.81)
    .. controls (1.72,-1.69) and (2.66,-1.27) .. (2.96,-0.56)
    .. controls (3.26,0.15) and (3.10,1.15) .. (2.66,1.39)
    .. controls (2.44,1.51) and (2.32,1.59) .. (R)}

  \def\dentarc{%
    .. controls (1.32,0.99) and (1.26,-0.28) .. (0.38,-0.28)
    .. controls (-0.34,-0.28) and (-0.70,0.82) .. (L)}

  \def\freearc{%
    .. controls (-0.45,0.74) and (1.12,0.87) .. (R)}

  \fill[black!8]  (L) \commonarc \dentarc -- cycle;
  \fill[black!24] (L) \freearc   \dentarc -- cycle;

  \draw[line width=.8pt] (L) \commonarc \dentarc -- cycle;
  \draw[line width=.7pt,dashed] (L) \freearc
    node[pos=.52,above=3pt] {$S\setminus C$};

  \node at (-1.32,-0.43) {$\Omega$};
  \node at (0.34,0.38) {$E\setminus\overline{\Omega}$};
  \node[below=2pt] at (0.38,-0.28) {$\Sigma\setminus C$};
  \node[right=3pt] at (2.96,-0.56) {$C$};
\end{tikzpicture}
\caption{A schematic plane section of $\Omega$ and its outward minimizing hull $E$.}
\label{fig:hull-contact}
\end{figure}
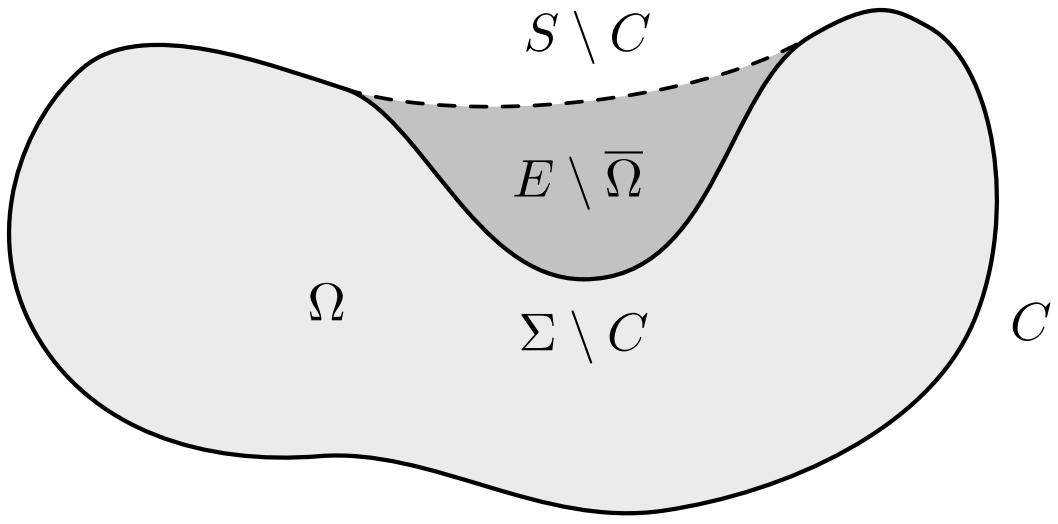

Let $\overline B(c,R)$ be a smallest closed ball containing the convex hull $K$. Each directional extremum of $\overline E$ is attained on $S$, and $\Sigma\subset\overline E$. Then, using the fact the widths are preserved under taking the convex hull, we have $\W(S)\geq\W(K)$. Combining this with \eqref{eq:topping} and~\eqref{eq:radius}, we obtain
\begin{equation}\label{eq:hullwidth}
  I_*\geq\W(K)\geq 2\pi R\,.
\end{equation}
We also have $\Omega\subset\operatorname{int}K$, since every linear function attains its extrema on $\overline\Omega$ at the boundary. Hence $\operatorname{int}K$ is an admissible competitor in the least-perimeter problem, which gives $|S|\leq P(K)$.

For a closed $C^{1,1}$ surface $M$, the first variation of area under dilations about the center $c$ implies $|M|=\int_M H_M\langle x-c,\nu_M\rangle\,d\mu$. We apply this identity to both $\Sigma$ and $S$. Since the integrals on $C$ agree and the free part of $S$ is minimal, we conclude that
\begin{equation}\label{eq:area}
  |\Sigma|-|S|
  =\int_{\Sigma\setminus C}H\langle x-c,\nu\rangle\,d\mu
  \leq R\int_{\Sigma\setminus C}|H|\,d\mu=Rd\,.
\end{equation}
Substituting $I=I_*+d$ and using~\eqref{eq:area} yields
\begin{align*}
  I^2-4\pi|\Sigma|
  &\geq I_*^2-4\pi|S|+2(I_*-2\pi R)d+d^2\\
  &\geq \W(K)^2-4\pi P(K)+d^2\,,
\end{align*}
where the last step follows from~\eqref{eq:hullwidth} and $|S|\leq P(K)$. This proves the inequality~\eqref{eq:comparison}.
\end{proof}

\section{Proof of Theorem~\ref{thm:main}}

Now we prove Theorem~\ref{thm:main}. Let $\Sigma$ be as in Theorem~\ref{thm:main}. Since the bounded domain enclosed by $\Sigma$ lies in the convex hull $K=\conv\Sigma$, the set $K$ has
nonempty interior. If $\Sigma$ is smooth, substituting the Minkowski's inequality~\eqref{eq:convex} into \eqref{eq:comparison} gives
\begin{equation}\label{eq:limit}
  \left(\int_\Sigma |H|\,d\mu\right)^2-4\pi|\Sigma|
  \geq \W(K)^2-4\pi P(K)\geq 0\,.
\end{equation}
This proves \eqref{eq:main} in smooth case. 

To deal with a $C^{1,1}$ surface, we write 
$\Sigma=F(M)$, where $F$ is a $C^{1,1}$ embedding of a closed
smooth surface $M$. By mollifying in charts and using a partition of
unity, we obtain smooth maps $F_j$ which converge to $F$ in $C^1(M)$ and
strongly in $W^{2,2}(M)$ as $j\to \infty$. Since $M$ is compact, $F_j$ is an
embedding for all sufficiently large $j$. Set $\Sigma_j=F_j(M)$
and denote its mean curvature by $H_j$. In local coordinates, $ 2H_j
  =-g_j^{ab}\langle\partial_a\partial_b F_j,\nu_j\rangle$, where $g_j$ and $\nu_j$ are induced metric and unit outward normal along $F_j$.  
We see that $H_j\to
H$ in $L^2(M)$. The area densities also converge uniformly,
so
\begin{equation*}
  |\Sigma_j|\to|\Sigma|,
  \qquad
  \int_{\Sigma_j}|H_j|\,d\mu_j\to\int_\Sigma|H|\,d\mu\,.
\end{equation*}

The convex hulls $K_j=\conv\Sigma_j$ converge to $K$ in Hausdorff
distance. Therefore, for each $t\geq 0$, $|K_j+tB|\to|K+tB|$ as $j\to \infty$.
It follows from the Steiner formula \eqref{s2.steiner} that $P(K_j)\to P(K)$ and $\W(K_j)\to\W(K)$ as well. Passing to the
limit in \eqref{eq:limit} for $\Sigma_j$ gives the same estimate
for a $C^{1,1}$ surface $\Sigma$, and hence \eqref{eq:main}.

It remains to prove the rigidity result. Firstly, a round sphere obviously satisfies the equality in \eqref{eq:main}. Conversely,  suppose that equality holds in \eqref{eq:main} for some $\Sigma$. Then \eqref{eq:limit}
implies that its convex hull $K=\conv\Sigma$ satisfies $\W(K)^2=4\pi P(K)$, so $K=\overline B(c,r)$ is a ball of some radius $r>0$. For each direction $e\in\Sph^2$,
the maximum of $\langle x,e\rangle$ on $\Sigma$ is the same as
on $K$. Since $c+re$ is the only point of $K$ attaining this
maximum, it belongs to $\Sigma$. Thus $\partial K\subset\Sigma$.
The tangent planes agree along $\partial K$, so the inclusion
$\partial K\hookrightarrow\Sigma$ is a local diffeomorphism.
Its image is open in $\Sigma$ and is closed by compactness.
Then the connectedness of $\Sigma$ implies $\Sigma=\partial K$ is a round sphere. This completes the proof of Theorem~\ref{thm:main}.

\medskip
\noindent\textbf{AI declaration.}  The authors used OpenAI's GPT-6.2 Astra to help develop and check parts of the proof and to revise the exposition. The authors take full responsibility for the content of the paper.


\begin{thebibliography}{99}

\bibitem{AFM}
V. Agostiniani, M. Fogagnolo and L. Mazzieri, \emph{Minkowski inequalities via nonlinear potential theory}, Arch. Ration. Mech. Anal. \textbf{244} (2022), 51--85.

\bibitem{BH}
K. J. B\"or\"oczky and D. Hug, \emph{A reverse Minkowski-type inequality},
Proc. Amer. Math. Soc. \textbf{148} (2020), no.~11, 4907--4922.

\bibitem{CEK}
O. Chodosh, M. Eichmair and T. Koerber, \emph{On the Minkowski inequality near the sphere}, Int. Math. Res. Not. IMRN (2026), no.~13, article rnag142.

\bibitem{DHMT}
J. Dalphin, A. Henrot, S. Masnou and T. Takahashi, \emph{On the minimization of total mean curvature}, J. Geom. Anal. \textbf{26} (2016), 2729--2750.

\bibitem{FM}
M. Fogagnolo and L. Mazzieri, \emph{A sharp total mean curvature
inequality in $\mathbb R^3$}, arXiv:2612.06586.


\bibitem{Gibbons}
G. W. Gibbons, \emph{Collapsing shells and the isoperimetric inequality for black holes}, Classical Quantum Gravity \textbf{14} (1997), 2905--2915.

\bibitem{GL}
P. Guan and J. Li, \emph{The quermassintegral inequalities for $k$-convex starshaped domains}, Adv. Math. \textbf{221} (2009), 1725--1732.

\bibitem{Huisken}
G. Huisken, \emph{Inverse mean curvature flow and isoperimetric inequalities}, Marston Morse Lecture, Institute for Advanced Study, Princeton, March 20, 2009.

\bibitem{HI}
G. Huisken and T. Ilmanen, \emph{The inverse mean curvature flow and the Riemannian Penrose inequality}, J. Differential Geom. \textbf{59} (2001), 353--437.

\bibitem{LLspheres}
J. Li and X. Li, \emph{Minkowski inequality for mean-convex spheres},
arXiv:2612.04335.

\bibitem{LLsurfaces}
J. Li and X. Li, \emph{Minkowski inequality for surfaces},
arXiv:2612.06212.

\bibitem{Linhart}
J. Linhart, \emph{Kantenl\"angensumme, mittlere Breite und Umkugelradius konvexer Polytope}, Arch. Math. (Basel) \textbf{29} (1977), 558--560.

\bibitem{Minkowski}
H. Minkowski, \emph{Volumen und Oberfl\"ache}, Math. Ann. \textbf{57} (1903), 447--495.

\bibitem{Miura}
T. Miura, \emph{Topping's diameter conjecture for immersed surfaces}, arXiv:2611.01589.

\bibitem{Schneider}
R. Schneider, \emph{Convex bodies: The Brunn--Minkowski theory}, second expanded edition, Encyclopedia of Mathematics and its Applications, vol.~151, Cambridge University Press, Cambridge, 2014.


\bibitem{Topping}
P. M. Topping, \emph{Sharp diameter estimates via integral geometry}, arXiv:2610.34367.


\end{thebibliography}
\end{document}